\documentclass[10pt,reqno]{amsart}
\usepackage[T1]{fontenc}
\usepackage{lmodern,amssymb,microtype}
\newtheorem{theorem}{Theorem}[section]
\newtheorem{lemma}[theorem]{Lemma}
\newtheorem{corollary}[theorem]{Corollary}
\theoremstyle{remark}
\newtheorem{remark}[theorem]{Remark}
\newcommand{\Z}{\mathbb Z}
\newcommand{\Q}{\mathbb Q}
\newcommand{\R}{\mathbb R}
\newcommand{\rank}{\operatorname{rank}}
\newcommand{\dist}{\operatorname{dist}}
\title[On lattice sets not determined by their X-rays]{A quadratic lower bound for lattice sets not determined by their X-rays}
\author{Andreas Alpers}
\dedicatory{Dedicated to the memory of David G. Larman}
\address{Department of Mathematical Sciences,
University of Liverpool,
Liverpool L69 7ZL, United Kingdom}
\email{andreas.alpers@liverpool.ac.uk}
\date{}
\begin{document}
\begin{abstract}
Let $\psi_{\Z^d}(m)$, for $m\ge d\ge2$, denote
the least number $n$ for which there exist two
distinct $n$-point sets in $\Z^d$ with the same
X-rays in $m$ distinct directions spanning $\R^d$.
We show that $\psi_{\Z^d}(m)\ge m^2/9-O(m\log m)$,
with an absolute implied constant.
As a corollary, we establish the first sublinear
bound in the lattice setting on the number of
directions sufficient for uniqueness, improving
the classical theorem of R\'enyi (1952),
extended to higher dimensions by Heppes (1956):  for every $\varepsilon>0$
and all sufficiently large~$n$, any $n$-point set in $\Z^d$
is uniquely determined among finite lattice sets by its
X-rays in any $\lceil(3+\varepsilon)\sqrt n\rceil$ distinct
directions.
The proof relies on a $2$-adic estimate for the ranks
of catalecticant matrices. The quadratic lower bound also extends to
the support sizes of nonzero finitely supported
complex-valued functions with vanishing line sums. 
\end{abstract}
\maketitle

\section{Introduction}
A fundamental problem in geometric and discrete
tomography is the determination of geometric objects
from their X-rays; see \cite{Gardner,HK}.
Let $F$ be a finite subset of~$\R^d$, $d\ge2$.
The (discrete) X-ray of $F$ in direction $u$
(a one-dimensional linear subspace) assigns to each
line $\ell$ parallel to $u$ the number $|F\cap\ell|$.
Pairs of disjoint nonempty sets with equal X-rays,
known as switching components, are the basic
obstructions to uniqueness in discrete tomography,
a field with applications including crystallographic
imaging and statistical data security.

Following \cite{AL}, we define $\psi_{\Z^d}(m)$,
for $m\ge d\geq2$, as the least number $n$ for which there
exist two distinct $n$-point sets in $\Z^d$ with equal
X-rays in~$m$ distinct directions spanning $\R^d$.
We may assume that the two sets are disjoint, as their
common points can be deleted without affecting the
equality of their X-rays.

R\'enyi's theorem \cite{Renyi}, extended to higher
dimensions by Heppes \cite{Heppes}, states that any
$n$-point set in $\R^d$ is determined by its X-rays
in any $n+1$ distinct directions. In particular, the
corresponding minimum $\psi_{\R^d}(m)$ is at least $m$.
The bound is tight in the real plane, as is seen by
taking the two sets of alternate vertices of a regular
$2m$-gon. In the integer plane, equality is possible
only for $m\in\{2,3,4,6\}$; see
\cite[Theorem~2.2]{AL}.
Combining the excess-point bound of Bianchi and
Longinetti \cite[Proposition~3]{BL} with the
characterisation of affinely regular lattice polygons
in \cite[Theorem~4.1]{GG} yields the stronger lower
bound $\psi_{\Z^2}(m)\ge m+\frac12\sqrt m-O(1)$.
On the other hand, the upper bound
$\psi_{\Z^d}(m)=O(m^{d+1+\varepsilon})$ for every
fixed $d\ge2$ and $\varepsilon>0$ was established
in \cite[Theorem~3.3]{AL}.

We show that the linear lower bound can be
replaced by a quadratic one, thereby establishing
a qualitative separation between the orders of
growth of $\psi_{\Z^2}(m)$ and~$\psi_{\R^2}(m)$.
In particular, the number of directions sufficient
to determine an arbitrary $n$-point lattice set
is of order at most $\sqrt n$, rather than $n$.
\begin{theorem}\label{thm:main}
There exists an absolute constant $C>0$ such that, for all $m\ge d\ge2$,
\[
 \psi_{\Z^d}(m)\ge \frac{m^2}{9}-Cm\log m.
\]
\end{theorem}

The proof combines geometric, algebraic and arithmetic
arguments. Section~2 reduces the problem to the plane.
In Section~3, we pass from X-rays to moment forms
(cf.~\cite[Theorem~8]{AT}) and relate the size of
switching components to catalecticant ranks.
The key step in Section~4 is a $2$-adic rank estimate
for binary forms with many distinct rational linear
factors. In Section~5, we derive the quadratic lower
bound, strengthen the uniqueness theorem of
R\'enyi and Heppes in the lattice case, and extend
the quadratic bound to the support size of nonzero
finitely supported complex-valued functions with
vanishing line sums.
Section~6 concludes with further remarks, including
a comparison with the Prouhet--Tarry--Escott problem.

\section*{AI Declaration}
ChatGPT (OpenAI, GPT-6.2) was used to assist in
the development of the $2$-adic approach to
estimating catalecticant ranks and in refining
the proofs and exposition.
The author has independently checked the
mathematical arguments and takes full
responsibility for the contents of the paper.

\section{Reduction to the plane}

The following lemma (cf. 
\cite[Lemma~3.2]{AG}) enables us to reduce the proof
of Theorem~\ref{thm:main} to the planar case.
For completeness, we give a short proof.

\begin{lemma}\label{lem:projection}
Let $F_1,F_2\subset\Z^d$, $d\ge2$, be disjoint nonempty finite sets with equal X-rays in $m\ge2$ distinct directions $u_1,\ldots,u_m$. There exist disjoint sets $F_1',F_2'\subset\Z^2$ of the same respective cardinalities with equal X-rays in $m$ distinct directions.
\end{lemma}
\begin{proof}
Choose a linear map $T:\R^d\to\R^2$ with integer
matrix entries such that~$T$ is injective on
$F_1\cup F_2$ and the images $T(u_i)$ are one-dimensional 
and pairwise distinct.
To see that such maps exist, choose a nonzero
vector $z_i\in u_i$ for each~$i$.
The conditions $T(p-p')\ne0$ for distinct
$p,p'\in F_1\cup F_2$ and
$\det(Tz_i,Tz_j)\ne0$ for $i<j$
exclude only finitely many proper algebraic
subsets of the space of real $2\times d$ matrices.
Their complement is nonempty and open, so it
contains a rational matrix.
Multiplication by a common denominator yields
an integer matrix with the required properties. 
Since $m\ge2$, the determinant conditions also
ensure that $T$ has rank two.

Set $F_1':=T(F_1)$ and $F_2':=T(F_2)$.
For each line $\ell$ parallel to $T(u_i)$,
the inverse image $T^{-1}(\ell)$ is a union
of lines parallel to $u_i$.
Equality of the X-rays of~$F_1$ and~$F_2$ in
direction $u_i$, summed over the finitely many
such lines meeting $F_1\cup F_2$, gives
$|F_1\cap T^{-1}(\ell)|=|F_2\cap T^{-1}(\ell)|$.
By injectivity on $F_1\cup F_2$, we obtain
$|F_1'\cap\ell|=|F_2'\cap\ell|$.
This proves the assertion.
\end{proof}

In particular, $\psi_{\Z^d}(m)\ge\psi_{\Z^2}(m)$ for $m\ge d\ge2$. Note that Lemma~\ref{lem:projection} does not require the directions to span $\R^d$.
\section{Moments and catalecticants}

Let $F,F'\subset\Z^2$ be disjoint $n$-point sets,
$n\ge1$, with equal X-rays in $m\ge2$ distinct
directions and set $S:=F\cup F'$.
Each direction is parallel to a nonzero lattice
vector; otherwise every line in that direction
contains at most one lattice point and its X-ray
alone determines the set.
Define the linear functional $D:\Q[x,y]\to\Q$ by
\[
 D(f):=\sum_{p\in F}f(p)-\sum_{p\in F'}f(p)
\]
and the homogeneous moment forms
\[
 M_r(s,t):=D((sx+ty)^r)\in\Q[s,t],
 \qquad r\ge0,
\]
where $D$ acts on the variables $x,y$.
If $(a,b)\in\Z^2\setminus\{0\}$ is a direction
vector, then $-bx+ay$ is constant on every line
parallel to $(a,b)$. Equality of the corresponding
X-rays therefore implies $M_r(-b,a)=D((-bx+ay)^r)=0$ for all $r\ge0$. 
By homogeneity, $M_r$ vanishes on the line
$as+bt=0$ and is therefore divisible by $as+bt$.
Since the $m$ linear forms associated with the
directions are pairwise nonproportional, their
product divides~$M_r$ in~$\Q[s,t]$.

Choose a rational linear form $L(x,y)=\alpha x+\beta y$
that is injective on $S$.
If $M_r=0$ for $1\le r\le n$, then
\[
 0=M_r(\alpha,\beta)
 =\sum_{p\in F}L(p)^r-\sum_{p\in F'}L(p)^r
 \qquad(1\le r\le n).
\]
Newton's identities imply that the two multisets
of projected values coincide
(cf.~\cite[Lemma~3.3]{AG}).
By injectivity of $L$ on $S$, we obtain $F=F'$,
contradicting $F\cap F'=\varnothing$. 
Thus the least index $q$ for which $M_q\ne0$
exists, and by the divisibility established above,
\begin{equation} \label{eq:q}
 m\le q\le n.
\end{equation}
By the definition of $q$ and the binomial theorem,
$D$ vanishes on all polynomials of degree less than $q$.

For a binary form $P\in\Q[s,t]$ of degree $q$,
let $h_0,\ldots,h_q\in\Q$ be its normalised
coefficients, defined by
\[
 P(s,t)=\sum_{i=0}^q\binom qi h_i s^it^{q-i}.
\]
For every integer $0\le r\le q$, define the
$(q-r+1)\times(r+1)$ matrix $C_r(P)$ by
\[
 (C_r(P))_{ij}:=h_{i+j},
 \qquad 0\le i\le q-r,\quad 0\le j\le r.
\]
The matrix $C_r(P)$ is a Hankel matrix, known as
the $r$th catalecticant of $P$, a notion going
back to Sylvester \cite{Sylvester1852}.
Since
\[
 \frac{\partial^rP}{\partial s^j\partial t^{r-j}}
 =\frac{q!}{(q-r)!}
 \sum_{i=0}^{q-r}\binom{q-r}{i}
 h_{i+j}s^it^{q-r-i},
 \qquad 0\le j\le r,
\]
the matrix whose columns are the coefficient vectors
of these derivatives with respect to the monomial
basis $s^it^{q-r-i}$, $0\le i\le q-r$, is obtained
from $C_r(P)$ by multiplying its $i$th row by
the nonzero constant $q!/(i!(q-r-i)!)$.
Thus the rank of $C_r(P)$ equals the dimension
over $\Q$ of the space spanned by the partial
derivatives of $P$ of order~$r$.
By applying the chain rule to an invertible
rational linear substitution and its inverse,
we see that this dimension, and hence the rank
of $C_r(P)$, is invariant under such substitutions.

For $P=M_q$, the binomial theorem gives
$h_i=D(x^iy^{q-i})$.

\begin{lemma}\label{lem:rank}
For the first nonzero moment form $P=M_q$,
\[
 2n\ge\sum_{r=0}^q\rank C_r(P).
\]
\end{lemma}
\begin{proof}
Consider the Hankel moment matrix $\mathcal M$
whose rows and columns are indexed by the monomials
in $x,y$ of total degree at most $q$, with entries
$\mathcal M_{f,g}:=D(fg)$. 
For $p\in S$, let $c_p$ be the column vector of
evaluations of these monomials at~$p$.
By the standard rank-one decomposition of Hankel
moment matrices (cf.~\cite[Proposition~17.21]{Sch}),
we have
\[
 \mathcal M=\sum_{p\in F}c_pc_p^{\mathsf T}
 -\sum_{p\in F'}c_pc_p^{\mathsf T}.
\]
Since each summand has rank one,
$\rank\mathcal M\le 2n$.

Now order the rows by increasing monomial degree
and the columns by decreasing monomial degree,
and within each degree by increasing exponent of $x$.
The block whose rows are indexed by
$x^iy^{q-r-i}$ and whose columns are indexed by
$x^jy^{r-j}$ has entries
$D(x^{i+j}y^{q-i-j})=h_{i+j}$ and is therefore
$C_r(P)$.
Since $D$ vanishes on all polynomials of degree
less than $q$, the reordered matrix has the following block
triangular form, with possibly rectangular
diagonal blocks:
\[
 \begin{pmatrix}
 C_q(P)&0&\cdots&0\\
 *&C_{q-1}(P)&\cdots&0\\
 \vdots&\vdots&\ddots&\vdots\\
 *&*&\cdots&C_0(P)
 \end{pmatrix}.
\]
Selecting a nonsingular square submatrix of maximal
order in each diagonal block yields a nonsingular
block triangular submatrix of order
$\sum_{r=0}^q\rank C_r(P)$.
Consequently,
$2n\ge\rank\mathcal M
 \ge\sum_{r=0}^q\rank C_r(P)$.
\end{proof}

\section{An arithmetic estimate for catalecticants}
Write $v=v_2$ for the $2$-adic valuation on $\Q$,
with $v(0):=+\infty$.
Recall that
$v(xy)=v(x)+v(y)$ and
$v(x+y)\ge\min\{v(x),v(y)\}$,
with equality in the latter if $v(x)\ne v(y)$.  In particular, if a finite sum has a unique
summand of smallest valuation, then the
valuation of the sum equals that of this
summand. A nonzero rational linear form can be rescaled to have integer coefficients not both even; we call such a representative primitive at $2$. 
Reducing its coefficients modulo~$2$ yields one
of the three nonzero linear forms $s,t,s+t$
over $\mathbb F_2$.

\begin{lemma}\label{lem:balance}
Let $m\ge2$ and let $L_1,\ldots,L_m$ be pairwise nonproportional rational linear forms. After a suitable invertible rational linear
substitution and individual rescaling of the
resulting forms to be primitive at~$2$, the number
$a$ of forms reducing to $s$ modulo~$2$ satisfies
\[
 \lceil m/3\rceil\le a\le m/2.
\]
\end{lemma}
\begin{proof}
After individual rescaling, write $L_i=a_i s+b_i t$ with integer coefficients not both even. The idea is to balance the three residue classes
by successive linear substitutions that strictly
decrease the nonnegative integer-valued potential
\[
 \Phi:=\sum_{1\le i<j\le m}v(a_i b_j-a_j b_i).
\]

Suppose a residue class contains $m_0>m/2$ forms.
Each of the unimodular substitutions
$(s,t)\mapsto(s,t)$, $(s,t)\mapsto(t,s)$ and
$(s,t)\mapsto(s+t,t)$ permutes the three residue
classes modulo~$2$.
By choosing the appropriate substitution, we may
assume that the class of size $m_0$ is represented
by $s$.
These substitutions preserve primitivity at~$2$
and leave $\Phi$ unchanged, since each 
determinant $a_ib_j-a_jb_i$ is multiplied by $\pm1$.  Apply the substitution $(s,t)\mapsto(2s,t)$ to
all $m$ forms. Divide each of the $m_0$ forms
previously reducing to $s$ by $2$ to restore
primitivity at~$2$; all other forms remain
primitive at~$2$, since their coefficients
of $t$ are odd and unchanged. 
The substitution multiplies the first column of
each determinant $a_i b_j-a_j b_i$ by $2$,
increasing its valuation by one and hence
increasing $\Phi$ by $\binom m2$.
Dividing a form by $2$ divides one row of each
of the~$m-1$ determinants involving that form
by $2$, decreasing their valuations by one.
Thus the subsequent rescaling of the $m_0$ forms
decreases $\Phi$ by $m_0(m-1)$.
The total change in $\Phi$ is therefore
$
 \binom m2-m_0(m-1)=(m-1)(m/2-m_0)<0.
$

Iteration must terminate with all three classes of size at most $m/2$. A further unimodular substitution sends a largest class to $s$. Its size is at least $\lceil m/3\rceil$.
\end{proof}

\begin{lemma}\label{lem:arithmetic}
Let $P\in\Q[s,t]$ be a nonzero homogeneous polynomial of degree $q$ divisible by $m\ge2$ pairwise nonproportional rational linear forms. Set
\[
 k:=\max\{0,\lceil m/3\rceil-2\lfloor\log_2 q\rfloor\}.
\]
Then $2k\le q$ and, for every integer $0\le r\le q$,
\[
 \rank C_r(P)\ge 1+\min\{r,q-r,k\}.
\]
\end{lemma}
\begin{proof}
The proof proceeds in two stages.
First, using the balancing lemma and $2$-adic
weights, we locate a minimum-weight normalised
coefficient with index in $[k,q-k]$.
We then construct a square submatrix of $C_r(P)$
whose antidiagonal term has strictly smaller
valuation than every other term in the
determinant expansion, thereby proving
nonsingularity.

Since the $m$ linear forms are pairwise
nonproportional, their product divides $P$,
and hence $q\ge m\ge2$. Thus $k\le\lceil m/3\rceil\le m/2\le q/2$,
which gives $2k\le q$.  If $k=0$ the rank estimate follows from $P\ne0$, so assume $k\ge1$.
By Lemma~\ref{lem:balance} and invariance of
catalecticant rank under invertible rational
linear substitutions, we may assume, after
such a substitution, that
$P=GH$, where $G$ is a product of $m$ forms
primitive at~$2$, of which exactly $a$ reduce
to $s$, with
$\lceil m/3\rceil\le a\le m/2$.
The individual rescaling factors are absorbed
into $H$.
Set $e:=q-m=\deg H$ and write
\[
 P(s,t)=\sum_{i=0}^q c_i s^it^{q-i},
 \qquad c_i=\binom qi h_i.
\]

Define the weight of a term $cs^it^j$ by
$w(cs^it^j):=v(c)+i/2$, with $w(0):=+\infty$.
Write $G=\prod_{i=1}^m(\alpha_i s+\beta_i t)$.
Since $\alpha_i$ and $\beta_i$ are not both even,
the term $\alpha_i s$ has smaller weight than
$\beta_i t$ precisely when the factor reduces
to $s$ modulo~$2$.
Otherwise,~$\beta_i t$ has smaller weight.
In either case, the weights differ by at least~$1/2$. 
The weight is additive under multiplication
of nonzero terms.
Thus, among the terms $\prod_{i=1}^m U_i$,
$U_i\in\{\alpha_i s,\beta_i t\}$, obtained by expanding the product~$G$, the unique
minimum-weight choice yields a term
$\delta s^at^{m-a}$, where $\delta$ is odd since each
selected coefficient is odd.
Its weight is therefore~$a/2$. 
If the larger-weight term is chosen in exactly
$\kappa$ factors, then by additivity of $w$,
$w(\prod_{i=1}^m U_i)\ge a/2+\kappa/2$. 

Writing $H=\sum_{j=0}^e \gamma_j s^jt^{e-j}$, set
\[
 W:=\frac a2+\min_{0\le j\le e}
 w(\gamma_j s^jt^{e-j}).
\]
Consider a nonzero term in the expansion of $GH$
obtained by changing the minimum-weight choice
in $\kappa$ factors of $G$ and multiplying by
$\gamma_js^jt^{e-j}$.
Its exponent~$i$ in $s$ satisfies
$|i-(a+j)|\le\kappa$, since each change increases
or decreases the exponent of $s$ by one. 
Since $a+j\in[a,a+e]$, we have
$\kappa\ge |i-(a+j)|\ge\dist(i,[a,a+e])$,
where $\dist$ denotes ordinary distance on
the real line. 
By additivity of $w$ and the definition of~$W$, 
every such nonzero term has weight at least
$W+\kappa/2\ge W+\frac12\dist(i,[a,a+e])$.
Since $c_i$ is the sum of the coefficients of
all terms with exponent $i$ in $s$ obtained by expanding ~$GH$, the valuation
inequality gives
\begin{equation}\label{eq:weight}
 v(c_i)+i/2\ge W+\tfrac12\dist(i,[a,a+e]).
\end{equation}

Choose $j_0$ such that $\gamma_{j_0}s^{j_0}t^{e-j_0}$
has minimum weight among the terms of $H$,
and set $i_0:=a+j_0\in[a,a+e]$.
The product
$
 (\delta s^at^{m-a})(\gamma_{j_0}s^{j_0}t^{e-j_0})
 =\delta\gamma_{j_0}s^{i_0}t^{q-i_0}
$
has weight $W$.
Since $a+j=i_0$ implies $j=j_0$, every other
term with exponent~$i_0$ in $s$ obtained by
expanding $GH$ differs from
the minimum-weight choice in at least one
factor of $G$ and thus has weight at least
$W+1/2$.
Each such term has a coefficient of valuation
strictly greater than $v(\delta\gamma_{j_0})$.
By the equality condition in the valuation
inequality, $v(c_{i_0})=v(\delta\gamma_{j_0})$.
Together with \eqref{eq:weight}, this gives
\[
 \min_{0\le i\le q}\{v(c_i)+i/2\}
 =v(c_{i_0})+i_0/2=W.
\]

Let $q_0:=\lfloor\log_2 q\rfloor$.
By Legendre's formula (see, e.g.,~\cite[Theorem~416]{HW}),
\[
 v\left(\binom qi\right)=\sum_{j=1}^{q_0}
 \left(
 \left\lfloor\frac q{2^j}\right\rfloor
 -\left\lfloor\frac i{2^j}\right\rfloor
 -\left\lfloor\frac{q-i}{2^j}\right\rfloor
 \right).
\]
Since each summand is either $0$ or $1$, we have
$0\leq v\left(\binom qi\right)\le q_0$.
Set $w_i:=w(h_i s^it^{q-i})=v(h_i)+i/2$,
where $h_i=c_i/\binom qi$. 
By the preceding bound and \eqref{eq:weight}, we have
\[
 w_i\ge W+\tfrac12\dist(i,[a,a+e])-q_0.
\]
Since $k\ge1$, we have $k=\lceil m/3\rceil-2q_0$.
By Lemma~\ref{lem:balance},
$\min\{a,m-a\}\ge k+2q_0$.
Thus $i<k$ implies $a-i\ge2q_0+1$,
and $i>q-k$ implies $i-(a+e)\ge2q_0+1$.
Consequently, for every $i\notin[k,q-k]$,
we have $\dist(i,[a,a+e])\ge2q_0+1$
and hence $w_i\ge W+1/2$,
whereas $w_{i_0}=W-v\left(\binom q{i_0}\right)\le W$.  

Let $i_1$ be the smallest index attaining the
minimum of the normalised weights $w_i$.
Since $w_{i_1}\le w_{i_0}\le W<+\infty$, we have
$v(h_{i_1})<+\infty$.
Moreover, since $w_i\ge W+1/2$ for
$i\notin[k,q-k]$, we obtain
\begin{equation}\label{eq:j}
 k\le i_1\le q-k.
\end{equation} 

Fix $r$ and set $\rho:=\min\{r,q-r,k\}$.
Since $\rho\le k$, \eqref{eq:j} gives
\[
 0\le i_1-\rho\le q-2\rho=(q-r-\rho)+(r-\rho).
\]
As both summands on the right are nonnegative,
there exist nonnegative integers $b,c$ with
$b+c=i_1-\rho$, $b\le q-r-\rho$ and $c\le r-\rho$.
Take the submatrix of $C_r(P)$ with rows
$b,\ldots,b+\rho$ and columns $c,\ldots,c+\rho$.
Since $b+c+\rho=i_1$, its antidiagonal entries
are all $h_{i_1}$. 

Every product in the determinant expansion is
of the form $\prod_{j=0}^\rho h_{\nu_j}$, where
$\nu_j=i_1-\rho+j+\sigma(j)$ for some permutation
$\sigma$ of $\{0,\ldots,\rho\}$.
The indices of its factors sum to
\[
 \sum_{j=0}^\rho\nu_j
 =(\rho+1)(i_1-\rho)+2\sum_{j=0}^\rho j=(\rho+1)i_1.
\]
For every permutation other than the
antidiagonal permutation, at least one of
the indices $\nu_j$ is strictly less than $i_1$. 
By the choice of $i_1$, we have $w_i\ge w_{i_1}$
for all $i$, with strict inequality for $i<i_1$.
Thus, for every product other than the
antidiagonal product,
\[
 v\left(\prod_{j=0}^\rho h_{\nu_j}\right)
 =\sum_{j=0}^\rho w_{\nu_j}-\frac{(\rho+1)i_1}{2}
 >(\rho+1)v(h_{i_1})=v(h_{i_1}^{\rho+1}).
\]
Since signs do not affect valuations, the
antidiagonal term has strictly smaller
valuation than every other term in the
determinant expansion.
By the equality condition in the valuation
inequality, the determinant has valuation
$(\rho+1)v(h_{i_1})<+\infty$ and is therefore nonzero.
Hence $\rank C_r(P)\ge \rho+1$, as required.
\end{proof}

\section{Lower bounds}
\begin{proof}[Proof of Theorem~\ref{thm:main}]
By Lemma~\ref{lem:projection} it suffices to consider two disjoint $n$-point sets in $\Z^2$ with equal X-rays in $m$ distinct directions. Let $q$ be the degree of their first nonzero moment form. Lemmas~\ref{lem:rank} and \ref{lem:arithmetic} give
\begin{equation}\label{eq:bound}
 2n\ge\sum_{r=0}^q(1+\min\{r,q-r,k\})=(k+1)(q+1-k),
\end{equation}
where $k:=\max\{0,\lceil m/3\rceil-2\lfloor\log_2 q\rfloor\}$ and $2k\le q$.

We may assume that $n<m^2$ as otherwise there is nothing to prove. By \eqref{eq:q}, $m\le q\le n<m^2$. For large $m$, set $k_0:=\lceil m/3\rceil-2\lfloor 2\log_2 m\rfloor>0$. Then $k\ge k_0$. Since $(k+1)(q+1-k)$ is nondecreasing in $k$ for $0\le k\le q/2$, we obtain
\[
 2n\ge(k_0+1)(q+1-k_0)
 \ge(k_0+1)(m+1-k_0).
\]Since $k_0=m/3+O(\log m)$, we have
\[
\begin{aligned}
 (k_0+1)(m+1-k_0)
 &=\left(\frac m3+O(\log m)\right)
   \left(\frac{2m}{3}+O(\log m)\right)\\
 &=\frac{2m^2}{9}+O(m\log m).
\end{aligned}
\]Consequently, $n\ge m^2/9-O(m\log m)$,
with an absolute implied constant.
Increasing this constant, if necessary, covers
the finitely many remaining values of $m$.
\end{proof}

The following consequence of Theorem~\ref{thm:main}
strengthens the uniqueness theorem of R\'enyi and
Heppes in the lattice case
(cf.~\cite[Corollary~2.3]{AL}).

\begin{corollary}\label{cor:unique}
For every $\varepsilon>0$ and all sufficiently
large $n$, any set of at most $n$ points in
$\Z^d$, $d\ge2$, is determined among finite
subsets of $\Z^d$ by its X-rays in any
$\lceil(3+\varepsilon)\sqrt n\rceil$
distinct directions.
\end{corollary}
\begin{proof}
Suppose that a set of at most $n$ points and a
distinct finite lattice set have equal X-rays in
$m:=\lceil(3+\varepsilon)\sqrt n\rceil$
distinct directions.
Their cardinalities are equal, as is seen by
summing the line counts in one direction.
Deleting their common points and applying
Lemma~\ref{lem:projection} yields
$n\ge\psi_{\Z^2}(m)$.
By Theorem~\ref{thm:main},
\[
 n\ge\psi_{\Z^2}(m)
 \ge\frac{(3+\varepsilon)^2}{9}n
 -O(\sqrt n\log n),
\]
a contradiction for sufficiently large $n$.
\end{proof}

\begin{corollary}\label{cor:weighted}
There exists an absolute constant $C>0$ such that,
for every $d\ge2$, any nonzero finitely supported
function $f:\Z^d\to\mathbb C$ satisfying
$\sum_{p\in\rho\cap\Z^d}f(p)=0$ for every line
$\rho$ parallel to one of $m\ge2$ distinct
directions satisfies
\[
 |\operatorname{supp}f|
 \ge \frac{2m^2}{9}-Cm\log m.
\]
\end{corollary}
\begin{proof}
By the proof of Lemma~\ref{lem:projection},
we may project the support of $f$ injectively
into~$\Z^2$, carrying the function values along
and preserving the vanishing line sums in $m$
distinct directions.
These directions are necessarily parallel to
nonzero lattice vectors, since otherwise the
vanishing line sums would force $f=0$.

On the projected support, the line-sum equations
form a homogeneous linear system with coefficients
in $\{0,1\}$.
Since its coefficient matrix has the same rank
over $\Q$ and $\mathbb C$, there exists a nonzero
rational-valued solution $\omega$ with support
of cardinality $N\le|\operatorname{supp}f|$.

Define
$D_\omega(\varphi):=\sum_p\omega(p)\varphi(p)$
and $M_r(s,t):=D_\omega((sx+ty)^r)$.
As in Section~3, the vanishing line sums imply
that each $M_r$ is divisible by $m$ pairwise
nonproportional rational linear forms.
The Vandermonde determinant for a rational
linear form injective on $\operatorname{supp}\omega$
ensures that at least one of $M_0,\ldots,M_{N-1}$
is nonzero.
Thus the least index $q$ for which $M_q\ne0$
satisfies $m\le q\le N-1$.

The proof of Lemma~\ref{lem:rank}, with the
weights $\omega(p)$ in place of the coefficients
$\pm1$, gives $N\ge\rank C_0(M_q)+\cdots+\rank C_q(M_q)$. 
Applying Lemma~\ref{lem:arithmetic} and arguing
as in the proof of Theorem~\ref{thm:main},
where we may assume $N<m^2$, yields the
asserted bound.
\end{proof}

In matrix terms, Corollary~\ref{cor:weighted}
gives a quadratic lower bound on the minimum
support size of a nonzero kernel vector of a
lattice projection matrix. In compressed sensing,
this quantity is known as the spark of the matrix~\cite{DE}.

\section{Concluding remarks}
\begin{remark}
The proof of Theorem~\ref{thm:main} also yields
an explicit lower bound for each~$m$.
Indeed, by \eqref{eq:q} and \eqref{eq:bound},
\[
 \psi_{\Z^d}(m)\ge\min_{q\in\Z,\ q\ge m}
 \max\left\{q,
 \left\lceil\frac{(k+1)(q+1-k)}2\right\rceil
 \right\},
\]
where
$k:=\max\{0,\lceil m/3\rceil-2\lfloor\log_2 q\rfloor\}$.
This estimate does not improve upon the elementary
lower bound $m$ for $2\le m\le27$.
Its main significance is asymptotic.
\end{remark}

\begin{remark}
The dimensional reduction in Lemma~\ref{lem:projection}
can be complemented by the familiar doubling
construction (cf.~\cite{BL,AL}).
Together, they give
\[
 \psi_{\Z^2}(m)\le\psi_{\Z^d}(m)
 \le 2^{d-2}\psi_{\Z^2}(m-d+2)
\]
for all $m\ge d\ge2$.Indeed, for $d\ge3$, let $F,F'\subset\Z^{d-1}$
be two distinct sets of cardinality
$\psi_{\Z^{d-1}}(m-1)$ with equal X-rays in
$m-1$ distinct directions spanning~$\R^{d-1}$.
The sets $
 (F\times\{0\})\cup(F'\times\{1\})$ and 
 $(F'\times\{0\})\cup(F\times\{1\})$
have equal X-rays in the original $m-1$ directions
and in the direction of the last coordinate axis.
Consequently,
$
 \psi_{\Z^d}(m)\le2\psi_{\Z^{d-1}}(m-1),
$
and iteration gives the upper bound. Combining this inequality with the planar case
of \cite[Theorem~3.3]{AL} gives
\[
 \psi_{\Z^d}(m)
 \le C_\varepsilon 2^{d-2}(m-d+2)^{3+\varepsilon}
\]
for every $\varepsilon>0$, where $C_\varepsilon$
depends only on $\varepsilon$.
For fixed $d>2$, this improves the exponent
$d+1+\varepsilon$ in the bound established
in \cite[Theorem~3.3]{AL}.
\end{remark}

\begin{remark}
The Prouhet--Tarry--Escott problem $\mathrm{PTE}_d$
asks for two distinct multisets of points in $\Z^d$
with equal polynomial moments up to total degree~$k$.
The geometric problem $\mathrm{GP}_2$ introduced
in \cite{AT} additionally requires equality of X-rays
in $k+1$ distinct directions for finite subsets
of $\Z^2$.
Its minimum solution size is $\psi_{\Z^2}(k+1)$.
Solutions of $\mathrm{GP}_2$ yield solutions of
$\mathrm{PTE}_2$ \cite[Theorem~8]{AT} and hence,
via suitable integer linear functionals, solutions
of $\mathrm{PTE}_1$ \cite[Remark~4.3]{AL}.
For $\mathrm{PTE}_1$, the known lower and upper
bounds on the minimum solution size are $k+1$
and $O(k^2)$ \cite[Theorems~408 and 409]{HW},
whereas for $\mathrm{GP}_2$ they are now
$\Omega(k^2)$ and $O(k^{3+\varepsilon})$
for every $\varepsilon>0$.
Thus our lower bound for $\mathrm{GP}_2$ matches
the order of the upper bound for $\mathrm{PTE}_1$.
In particular, subquadratic-sized solutions of
$\mathrm{PTE}_1$ cannot, for sufficiently large $k$,
be obtained by size-preserving projections of
solutions of $\mathrm{GP}_2$.
\end{remark}

\end{document}